\documentclass[preprint,12pt]{elsarticle}
\usepackage{amsmath,amssymb,amsfonts}
\usepackage{amsthm}

\newtheorem{theorem}{Theorem}[section]
\newtheorem{lemma}[theorem]{Lemma}
\newtheorem{coll}[theorem]{Corollary}
\newtheorem{prop}[theorem]{Proposition}
\newtheorem{conj}[theorem]{Conjecture}

\theoremstyle{remark}
\newtheorem{remark}[theorem]{Remark}

\newcommand{\dims}{\dim_{\mathrm s}}
\newcommand{\idim}{\mathrm{idim}}
\newcommand{\bdim}{\mathrm{bdim}}
\newcommand{\C}{\mathcal C}

\begin{document}

\begin{frontmatter}

\title{Poset dimension characterizes bounded expansion}

\author[add1]{Marcin Witkowski}
\address[add1]{Adam Mickiewicz University, Pozna\'n, Poland.\\
\texttt{mw@amu.edu.pl}}

\begin{abstract}
Joret, Micek and Wiechert proved that posets of bounded height whose cover graphs
belong to a fixed class with bounded expansion have bounded dimension. They
conjectured that this property characterizes bounded expansion among classes of
graphs closed under taking subgraphs. We prove this conjecture in a quantitative
form.

 We show that if every poset of height at most $2d+2$ whose cover graph is in the class has
dimension at most $k$, then every depth-$d$ minor of a graph in the class has edge
density less than $6k\log_2(2k)$. In particular, dimension bounds that are
polynomial in the height force polynomial expansion, and hence strongly sublinear
separators. So no polynomial bound exists for classes that contain bounded-degree
expanders, such as the graphs of book thickness at most $3$.

The main ingredient is a short counting argument, which answers a question of Joret and
Wiechert. It shows that every bipartite graph with average degree $x$ has a subgraph whose
associated height-two poset has dimension at least $x/(2\log_2(1+x))$. The
characterization also holds for interval dimension and for Boolean dimension.
\end{abstract}


\end{frontmatter}

\section{Introduction}\label{sec:intro}

The \emph{dimension} $\dim(P)$ of a poset $P$ is the least number of linear
extensions of $P$ whose intersection is $P$~\cite{DushnikMiller,Trotter}. The
\emph{cover graph} of $P$ is the graph on the elements of $P$ in which $x$ and
$y$ are adjacent if one of them covers the other. Much recent work concerns how
the structure of the cover graph controls the dimension. Kelly~\cite{Kelly}
constructed posets with planar cover graphs and arbitrarily large dimension.
In his construction the height grows with the dimension, and Streib and
Trotter~\cite{StreibTrotter} showed that this is unavoidable: posets with planar
cover graphs have dimension bounded in terms of their height. This was extended
to cover graphs of bounded treewidth~\cite{JMMTWW}, to cover graphs excluding a
fixed minor~\cite{Walczak}, to cover graphs excluding a fixed topological
minor~\cite{Walczak,MicekWiechert}, and finally to all classes with bounded
expansion.

\begin{theorem}[Joret, Micek and Wiechert~\cite{JMW}]\label{thm:JMW}
For every class $\C$ of graphs with bounded expansion and every $h\ge1$,
posets of height at most $h$ whose cover graphs are in $\C$ have bounded
dimension.
\end{theorem}

Bounded expansion, introduced by Ne\v{s}et\v{r}il and Ossona de
Mendez~\cite{NO08,NObook}, is a robust notion of sparsity; see
Section~\ref{sec:prelim}. Joret, Micek and Wiechert conjectured that
Theorem~\ref{thm:JMW} characterizes it.

\begin{conj}[{\cite[Conjecture~9]{JMW}}]\label{conj:JMW}
Let $\C$ be a class of graphs closed under taking subgraphs. Then $\C$ has
bounded expansion if and only if, for every $h\ge1$, posets of height at most $h$
whose cover graphs are in $\C$ have bounded dimension.
\end{conj}

Joret, Micek, Ossona de Mendez and Wiechert~\cite{JMOW} proved the analogous
characterization of nowhere dense classes, in which bounded dimension is replaced by
dimension $O(n^{\varepsilon})$ for $n$-element posets. They wrote that the
backward direction of Conjecture~\ref{conj:JMW} ``remains surprisingly (and
frustratingly) open''. As a first step they proposed the following
conjecture~\cite[Conjecture~19]{JMOW}. The same question had been asked by
Wiechert and Joret at the Order \& Geometry Workshop in 2016~\cite{OG16}.

\begin{conj}[\cite{JMOW,OG16}]\label{conj:bip}
Let $\C$ be a class of bipartite graphs closed under taking subgraphs such that,
seeing the graphs in $\C$ as posets of height at most $2$, these posets have
bounded dimension. Then the graphs in $\C$ have bounded average degree.
\end{conj}

We prove both conjectures. For a bipartite graph $G$ with a fixed bipartition
$(A,B)$, let $P_G$ denote the poset on $V(G)$ in which $a<b$ if and only if
$a\in A$, $b\in B$ and $ab\in E(G)$. Following~\cite{OG16}, let
\[
   \dims(G):=\max\{\dim(P_H): H\subseteq G\}.
\]
In the companion paper~\cite{WitkowskiLS}, $\dims(G)$ is called the \emph{hidden
dimension} of $P_G$, since it is the largest dimension of a poset obtained from $P_G$
by deleting comparabilities.

\begin{theorem}\label{thm:count}
Every bipartite graph $G$ of average degree $x>0$ satisfies
\[
   \dims(G)\ \ge\ \frac{x}{2\log_2(1+x)} .
\]
\end{theorem}

\begin{coll}\label{cor:bip}
Let $k\ge1$ be an integer. If $G$ is a bipartite graph with $\dims(G)\le k$, then the
average degree of $G$ is less than $6k\log_2(2k)$. In particular,
Conjecture~\ref{conj:bip} holds.
\end{coll}

Let $\nabla_d(G)$ denote the maximum edge density $|E(H)|/|V(H)|$ of a depth-$d$
minor $H$ of $G$ (see Section~\ref{sec:prelim}). A class has bounded expansion if
$\nabla_d$ is bounded on the class for every $d$.

\begin{theorem}\label{thm:main}
Let $\C$ be a class of graphs closed under taking subgraphs, and let $d\ge0$ and
$k\ge1$ be integers. If every poset of height at most $2d+2$ whose cover graph is
in $\C$ has dimension at most $k$, then
\[
   \nabla_d(G)\ <\ 6k\log_2(2k)\qquad\text{for every }G\in\C .
\]
Consequently Conjecture~\ref{conj:JMW} holds.
\end{theorem}

The bound in Theorem~\ref{thm:main} depends on $d$ only through $k$. The logarithmic factor
can be removed with a stronger form of Theorem~\ref{thm:count} from~\cite{WitkowskiLS}, and
the resulting linear bound is best possible up to the constant factor; see
Remark~\ref{rem:sharp}. For the following consequences the logarithm does not matter.

\begin{coll}\label{cor:poly}
Let $\C$ be a class of graphs closed under taking subgraphs. Suppose there is a
polynomial $p$ such that, for every $h\ge1$, every poset of height at most $h$ whose cover
graph is in $\C$ has dimension at most $p(h)$. Then $\C$ has polynomial expansion, that is,
$\nabla_d$ is bounded on $\C$ by a polynomial in $d$.
\end{coll}

Polynomial expansion implies strongly sublinear separators, by a result of Plotkin,
Rao and Smith~\cite{PRS} (see also~\cite{DvorakNorin}). Hence polynomial dimension
bounds force small separators. Here a \emph{balanced separator} of an $n$-vertex
graph is a set of vertices whose removal leaves components with at most $2n/3$
vertices each.

\begin{coll}\label{cor:sep}
Let $\C$ be a class of graphs closed under taking subgraphs. Suppose that posets of
height at most $h$ with cover graphs in $\C$ have dimension at most $p(h)$, for a
polynomial $p$. Then there is $\varepsilon>0$ such that every $n$-vertex graph in $\C$
has a balanced separator of size $O(n^{1-\varepsilon})$. In particular, no such
polynomial exists if $\C$ contains an infinite family of bounded-degree expanders.
\end{coll}

This applies, for example, to the graphs of book thickness at most $3$ and to the
graphs of queue number at most $2$, which contain bounded-degree expanders~\cite{DSW}. These
classes have bounded expansion~\cite{NOW}. So for posets with such cover graphs
the dimension is bounded in terms of the height by Theorem~\ref{thm:JMW}, but it
is not bounded by any polynomial in the height. For these two classes, posets constructed by
Joret, Micek and Wiechert~\cite{JMWplanar} even give an exponential lower bound; see
Remark~\ref{rem:converse}. By contrast, posets of height $h$
with planar cover graphs have dimension $O(h^6)$~\cite{KMT}, and even
$O(h^3)$~\cite{GorskySeweryn}.

The proof of Theorem~\ref{thm:count} is a counting argument. We say that a linear order
of $V(G)$ reverses an edge $ab$ of $G$, where $a\in A$ and $b\in B$, if $b$ comes before
$a$. If $H$ is a spanning subgraph of $G$ with $\dim(P_H)\le r$, then the set of deleted
edges is the union of $r$ sets, each consisting of all edges reversed by some linear order.
There are few such sets, because each of them comes from an acyclic orientation of $G$. So
for small $r$ there are not enough unions to account for all spanning subgraphs.
Theorem~\ref{thm:main} follows from Theorem~\ref{thm:count} and a simple way of
turning a model of a depth-$d$ minor into a poset of height at most $2d+2$
(Lemma~\ref{lem:model}). The poset contains the height-two poset of the minor as an
induced subposet. 

Section~\ref{sec:intbool} deals with interval dimension and Boolean dimension. There we
also extend a remark of Micek~\cite{OG16} on Boolean dimension to comparability graphs of
large girth (Proposition~\ref{prop:boolgirth}).
Section~\ref{sec:remarks} discusses the sharpness of Theorem~\ref{thm:main} and shows that
the converse of Corollary~\ref{cor:poly} fails.

\section{Preliminaries}\label{sec:prelim}

\paragraph{Posets}
All posets and graphs in this paper are finite. A \emph{realizer} of a poset $P$ is a family of linear extensions of $P$ whose
intersection is $P$. Dimension does not increase when passing to an induced
subposet, and $\dim(P)=\dim(P^*)$ for the dual poset $P^*$. The \emph{height} of
$P$ is the maximum size of a chain.

For a bipartite graph $G$ with bipartition $(A,B)$, the poset $P_G$ has height at
most $2$. Its cover graph is $G$, and so is its \emph{comparability graph}, in which any two
comparable elements are adjacent. Choosing the opposite bipartition in some components of
$G$ replaces the corresponding components of $P_G$ by their duals. The dimension of a disjoint
union of posets is the maximum of $2$ and the dimensions of the
parts~\cite{Trotter}. Hence $\dim(P_G)$ does not depend on the chosen bipartition,
which justifies speaking of the dimension of a bipartite graph as in
Conjecture~\ref{conj:bip}. If $H\subseteq G$, then $P_H$ is an induced subposet of
$P_{H'}$, where $H'$ is the spanning subgraph of $G$ with $E(H')=E(H)$. Thus
$\dims(G)$ is attained by a spanning subgraph.

If $|A|=|B|=n$, then $P_G$ is called a height-two poset on $n+n$ points. For $t\ge2$, the
\emph{standard example} $S_t$ is the poset $P_G$ in which $G$ is $K_{t,t}$ minus a perfect
matching. It has dimension $t$~\cite{DushnikMiller,Trotter}.

\paragraph{Sparsity}
A graph $H$ is a \emph{depth-$d$ minor} of $G$ if there are pairwise disjoint sets
$V_h\subseteq V(G)$, $h\in V(H)$, with the following properties. Each $G[V_h]$ is
connected and contains a vertex $c_h$ at distance at most $d$ from every vertex of
$V_h$ in $G[V_h]$. For every edge $hh'$ of $H$, some edge of $G$ joins $V_h$ and $V_{h'}$.
The family $(V_h,c_h)_{h\in V(H)}$ is a \emph{model} of $H$ in $G$. Every subgraph
of a depth-$d$ minor is again a depth-$d$ minor, and depth-$d$ minors are depth-$(d+1)$
minors. Let $\nabla_d(G)$ be the maximum of $|E(H)|/|V(H)|$ over all depth-$d$ minors
$H$ of $G$. A class $\C$ has \emph{bounded expansion} if
$\sup_{G\in\C}\nabla_d(G)<\infty$ for every $d\ge0$~\cite{NO08,NObook}. It has
\emph{polynomial expansion} if this supremum is bounded by a polynomial in $d$.

\section{The counting argument}\label{sec:count}

Let $G$ be a bipartite graph with bipartition $(A,B)$. For a linear order $L$ of $V(G)$ let
\[
   \rho_L:=\{ab\in E(G): a\in A,\ b\in B,\ b<_L a\}
\]
be the set of edges of $G$ that are \emph{reversed} by $L$. Let $H$ be a spanning
subgraph of $G$, and let $L_1,\dots,L_r$ be a realizer of $P_H$. An edge $ab$ of $G$ with
$a\in A$ and $b\in B$ belongs to $H$ if and only if $a<_{L_i}b$ for every $i$. Hence
\begin{equation}\label{eq:union}
   E(G)\setminus E(H)=\rho_{L_1}\cup\dots\cup\rho_{L_r} .
\end{equation}

\begin{lemma}\label{lem:acyclic}
Let $G$ be a bipartite graph with $N$ vertices and average degree $x$. Then there are at
most $(1+x)^N$ distinct sets $\rho_L$.
\end{lemma}

\begin{proof}
Orient every edge of $G$ from its smaller to its larger end in $L$. This orientation is
acyclic, and $\rho_L$ is the set of edges oriented from $B$ to $A$. So it suffices to
bound the number of acyclic orientations of $G$. An acyclic orientation is determined by
its in-degrees: some vertex has in-degree $0$, so all its edges are directed away from it,
and we can delete this vertex, update the in-degrees and repeat. The in-degree of a vertex
$v$ of degree $d_v$ lies in $\{0,\dots,d_v\}$. Hence there are at most $\prod_v(d_v+1)$
acyclic orientations, a bound of Manber and Tompa~\cite{ManberTompa}, and
$\prod_v(d_v+1)\le(1+x)^N$ by the inequality between the arithmetic and the geometric mean.
\end{proof}

\begin{proof}[Proof of Theorem~\ref{thm:count}]
Let $N$ and $m=xN/2$ be the numbers of vertices and edges of $G$, and let $r=\dims(G)$.
Every spanning subgraph $H$ of $G$ satisfies~\eqref{eq:union} for some linear orders
$L_1,\dots,L_r$, with repetitions if necessary, so it is determined by $r$ sets
$\rho_L$. By Lemma~\ref{lem:acyclic}, $2^{xN/2}=2^m\le(1+x)^{rN}$. Taking logarithms gives
$x/2\le r\log_2(1+x)$.
\end{proof}

\section{Proofs of the main results}\label{sec:proofs}

\begin{proof}[Proof of Corollary~\ref{cor:bip}]
Let $x_0=6k\log_2(2k)$. Since $\log_2(2k)\le k$, we have $1+x_0\le1+6k^2<8k^3$. Hence
$\log_2(1+x_0)<3\log_2(2k)$, and so $x_0/(2\log_2(1+x_0))>k$. The function
$x/\log_2(1+x)$ is increasing for $x>0$, so Theorem~\ref{thm:count} gives $\dims(G)>k$ for
every bipartite graph $G$ of average degree at least $x_0$. This is the first statement.

For Conjecture~\ref{conj:bip}, suppose that all posets of graphs in $\C$ have dimension at
most $k$. Since $\C$ is closed under taking subgraphs, $\dims(G)\le k$ for every $G\in\C$,
so all graphs in $\C$ have average degree less than $6k\log_2(2k)$.
\end{proof}

The next lemma turns a model of a bipartite depth-$d$ minor $H$ into a poset of
bounded height that contains $P_H$.

\begin{lemma}\label{lem:model}
Let $H$ be a bipartite graph with bipartition $(X,Y)$, and let $H$ be a depth-$d$
minor of a graph $G$. Then there is a poset $Q$ with the following properties. Its
height is at most $2d+2$, its cover graph is a subgraph of $G$, and it contains $P_H$
as an induced subposet.
\end{lemma}

\begin{proof}
Let $(V_h,c_h)_{h\in V(H)}$ be a model of $H$ in $G$. For each $h$ fix a
breadth-first search tree $T_h$ of $G[V_h]$ rooted at $c_h$. Its depth is at most $d$.
For each edge $xy$ of $H$ with $x\in X$ and $y\in Y$, fix an edge $u_{xy}v_{xy}$ of
$G$ with $u_{xy}\in V_x$ and $v_{xy}\in V_y$. Let $D$ be the digraph on
$W=\bigcup_hV_h$ with the following arcs:
\begin{itemize}
\item the edges of $T_x$, for $x\in X$, directed away from $c_x$;
\item the edges of $T_y$, for $y\in Y$, directed towards $c_y$;
\item the arcs $u_{xy}\to v_{xy}$, for $xy\in E(H)$.
\end{itemize}
The arcs leaving a vertex of $V_x$ are tree arcs of $T_x$, which increase the depth,
and arcs $u_{xy}\to v_{xy}$ into sets $V_y$. The arcs leaving a vertex of $V_y$ are tree
arcs of $T_y$, which decrease the depth. Hence $D$ is acyclic. Every directed path of $D$
consists of at most $d$ arcs inside one tree $T_x$, followed by at most one arc
$u_{xy}\to v_{xy}$ and then at most $d$ arcs inside one tree $T_y$.

Let $Q$ be the poset on $W$ in which $u<_Qw$ if and only if $D$ contains a directed
path from $u$ to $w$. The elements of a chain of $Q$ lie on one directed path, so the
height of $Q$ is at most $2d+2$. If $w$ covers $u$ in $Q$, then the directed path from
$u$ to $w$ is a single arc, since any intermediate vertex would lie strictly between
them. So the cover graph of $Q$ is a subgraph of the underlying graph of $D$, which is a
subgraph of $G$.

Finally, consider the centres. In $D$ every $c_x$ with $x\in X$ is a source and every
$c_y$ with $y\in Y$ is a sink, so two centres can only be comparable as $c_x<_Qc_y$. A
directed path from $c_x$ to $c_y$ must use the arc $u_{xy}\to v_{xy}$, so it exists only
if $xy\in E(H)$. Conversely, if $xy\in E(H)$, then $T_x$ contains a directed path from
$c_x$ to $u_{xy}$, and $T_y$ contains one from $v_{xy}$ to $c_y$. Thus the subposet of
$Q$ induced by the centres is isomorphic to $P_H$.
\end{proof}

\begin{proof}[Proof of Theorem~\ref{thm:main}]
Let $x_0=6k\log_2(2k)$, and suppose that some $G\in\C$ satisfies $\nabla_d(G)\ge x_0$. Let
$H_0$ be a depth-$d$ minor of $G$ with $|E(H_0)|\ge x_0|V(H_0)|$. Fix a partition
$(X,Y)$ of $V(H_0)$ such that at least half of the edges of $H_0$ go between $X$ and
$Y$, for instance a maximum cut. Let $H_1$ be the spanning subgraph of $H_0$ formed
by these edges. Its average degree is $2|E(H_1)|/|V(H_0)|\ge x_0$. By
Corollary~\ref{cor:bip}, $H_1$ has a spanning subgraph $H$ with
$\dim(P_H)>k$, with respect to the bipartition $(X,Y)$. As a subgraph of $H_0$, the
graph $H$ is a depth-$d$ minor of $G$. By Lemma~\ref{lem:model} there is a poset $Q$ of
height at most $2d+2$ whose cover graph is a subgraph of $G$, and hence belongs to
$\C$, with $\dim(Q)\ge\dim(P_H)>k$. This contradicts the hypothesis.

For Conjecture~\ref{conj:JMW}, the forward direction is Theorem~\ref{thm:JMW}.
Conversely, suppose that for every $h$ the posets of height at most $h$ with cover
graphs in $\C$ have dimension at most $k_h$. Applying the first part with $k=k_{2d+2}$
bounds $\nabla_d$ on $\C$ for every $d\ge0$, so $\C$ has bounded expansion.
\end{proof}

\begin{proof}[Proof of Corollary~\ref{cor:poly}]
By Theorem~\ref{thm:main} with $k=\lfloor p(2d+2)\rfloor$, we have
$\nabla_d(G)<6k\log_2(2k)\le6k^2\le6\,p(2d+2)^2$ for every $G\in\C$ and every $d\ge0$.
\end{proof}

\begin{proof}[Proof of Corollary~\ref{cor:sep}]
By Corollary~\ref{cor:poly}, $\C$ has polynomial expansion. By the result of
Plotkin, Rao and Smith~\cite{PRS} (see~\cite{DvorakNorin}), classes with polynomial
expansion have strongly sublinear separators. On the other hand, let $G$ be an
$n$-vertex graph of maximum degree $\Delta$ such that $e(W,V(G)\setminus W)\ge\beta|W|$
for every $W$ with $|W|\le n/2$, where $\beta>0$. Let $S$ be a balanced separator of $G$ and put
$R=V(G)\setminus S$. We choose a union $U$ of components of $G-S$ as follows. If some
component has at least $(n-|S|)/3$ vertices, let $U$ be that component; then
$|R\setminus U|\ge n-|S|-2n/3$. Otherwise, add components to $U$ until
$|U|\ge(n-|S|)/3$; then $|R\setminus U|\ge(n-|S|)/3$. In both cases the smaller set $W$
of $U$ and $R\setminus U$ satisfies $n/3-|S|\le|W|\le n/2$. Every edge leaving $W$ ends
in $S$, so $\beta(n/3-|S|)\le\Delta|S|$, and hence $|S|\ge\beta n/(3(\Delta+\beta))$.
Consequently an infinite family of bounded-degree expanders has no strongly
sublinear separators. The graphs constructed in~\cite{DSW} satisfy the condition on $G$ with
the same $\beta$ for all of them, because they are bipartite and expand on both
sides~\cite[Lemma~9]{DSW}.
\end{proof}

\section{Interval and Boolean dimension}\label{sec:intbool}

An \emph{interval order} is a poset whose elements $v$ can be represented by real
intervals $[\ell_v,r_v]$ such that $u<v$ if and only if $r_u<\ell_v$. The \emph{interval
dimension} $\idim(P)$ is the least number of interval orders whose intersection is $P$.
The \emph{Boolean dimension} $\bdim(P)$ of Ne\v{s}et\v{r}il and
Pudl\'ak~\cite{NesetrilPudlak} is the least $r$ for which there are linear orders
$L_1,\dots,L_r$ and a function $\varphi:\{0,1\}^r\to\{0,1\}$ such that, for all $x\ne y$,
\[
   x<_Py\quad\Longleftrightarrow\quad
   \varphi\bigl(\mathbf 1[x<_{L_1}y],\dots,\mathbf 1[x<_{L_r}y]\bigr)=1 .
\]
Both parameters are at most $\dim(P)$, and they do not increase when passing to an
induced subposet. Theorem~\ref{thm:count} has the following analogues.

\begin{prop}\label{prop:idimbdim}
Let $k\ge1$ be an integer, and let $G$ be a bipartite graph of average degree $x$.
\begin{enumerate}
\item[(a)] If $x\ge6k\log_2(2k)$, then $G$ has a spanning subgraph $H$ with $\idim(P_H)>k$.
\item[(b)] If $x\ge2^{k/2+4}$, then $G$ has a spanning subgraph $H$ with $\bdim(P_H)>k$.
\end{enumerate}
\end{prop}

\begin{proof}
(a) The proofs of Theorem~\ref{thm:count} and Corollary~\ref{cor:bip} use realizers only through~\eqref{eq:union}. So
it suffices to show that~\eqref{eq:union} holds for suitable linear orders if $P_H$ is
the intersection of interval orders $I_1,\dots,I_r$. For each $j$ fix intervals that
represent $I_j$. Sort the vertices $a\in A$ by the right ends and the vertices $b\in B$
by the left ends of their intervals, and put $b$ before $a$ if these ends coincide. In
the resulting linear order $L_j$ of $V(G)$ we have $a<_{L_j}b$ if and only if $a<b$ in
$I_j$, for all $a\in A$ and $b\in B$. This gives~\eqref{eq:union}.

(b) Let $N$ and $m=xN/2$ be the numbers of vertices and edges of $G$, and suppose that
$\bdim(P_H)\le k$ for every spanning subgraph $H$ of $G$. For every $H$ there are linear
orders $L_1,\dots,L_k$ and a function $\varphi$ as in the definition of Boolean dimension.
Whether an edge of $G$ belongs to $H$ depends only on $\varphi$ and on which of the sets
$\rho_{L_1},\dots,\rho_{L_k}$ contain this edge. So $H$ is determined by these sets and
$\varphi$, and Lemma~\ref{lem:acyclic} gives $2^m\le(1+x)^{kN}\,2^{2^k}$. We take
logarithms and divide by $xN$. Since $m\le N^2/4$, we have $N\ge2x$, and we obtain
\[
   \frac12\ \le\ \frac{k\log_2(1+x)}{x}+\frac{2^k}{2x^2} .
\]
The right side decreases in $x$. For $x=2^{k/2+4}$ it is less than $0.38$ for every
$k\ge1$; the maximum is attained at $k=4$. So $x<2^{k/2+4}$.
\end{proof}

\begin{prop}\label{prop:analogues}
Theorem~\ref{thm:main} also holds with dimension replaced by interval dimension. It holds
with dimension replaced by Boolean dimension if the bound $6k\log_2(2k)$ is replaced by
$2^{k/2+4}$. Consequently Conjecture~\ref{conj:JMW} also holds for interval dimension and
for Boolean dimension.
\end{prop}

\begin{proof}
Replace Corollary~\ref{cor:bip} by Proposition~\ref{prop:idimbdim} in the proof of
Theorem~\ref{thm:main}. The rest of that proof only uses that the parameter does not
increase when passing to an induced subposet, and, for the forward direction, that it is
at most the dimension.
\end{proof}

The bound for Boolean dimension is exponential in $k$. This cannot be avoided: posets on
$2n$ points have Boolean dimension $O(\log n)$~\cite{NesetrilPudlak}, while $K_{n,n}$ has
average degree $n$.

Micek~\cite{OG16} observed that height-two posets have unbounded Boolean dimension.
He compared the number of height-two posets with the number of posets of bounded
Boolean dimension. By~\cite{NesetrilPudlak} and~\cite[Remark~6.1]{WitkowskiLS}, the maximum Boolean
dimension of height-two posets on $n+n$ points is $\Theta(\log n)$, even among those
without the standard example $S_3$. Proposition~\ref{prop:idimbdim}(b) shows more.

\begin{prop}\label{prop:boolgirth}
Let $\C$ be a class of bipartite graphs that is closed under taking subgraphs and has
unbounded average degree. Then the posets $P_H$, for all $H\in\C$ and all bipartitions of
$H$, have unbounded Boolean dimension. In particular, for all $g$ and $k$ there is a height-two poset whose comparability
graph has girth at least $g$ and whose Boolean dimension exceeds $k$.
\end{prop}

\begin{proof}
The first statement is immediate from Proposition~\ref{prop:idimbdim}(b). For the
second, recall that there are graphs with girth at least $g$ and arbitrarily large
chromatic number (Erd\H{o}s~\cite{Erdos59}), and hence with arbitrarily large minimum
degree. A bipartite subgraph containing at least half of their edges still has
girth at least $g$. Therefore the bipartite graphs of girth at least $g$ form a class closed
under taking subgraphs with unbounded average degree.
\end{proof}

By contrast, posets whose cover graphs have bounded treewidth have bounded Boolean
dimension regardless of their height~\cite{FelsnerMeszarosMicek}.

\section{Concluding remarks}\label{sec:remarks}

\begin{remark}[A better bound]\label{rem:sharp}
The bound in Theorem~\ref{thm:main} can be improved by a more careful count. In the
companion paper~\cite{WitkowskiLS}, a weighted version of the argument in
Section~\ref{sec:count} is used to show that $\dims(G)>x/20$ for every bipartite graph $G$
of average degree $x>0$. With this bound in place of Corollary~\ref{cor:bip}, the proof of
Theorem~\ref{thm:main} gives $\nabla_d(G)<20k$. This only affects the quantitative bounds:
Conjectures~\ref{conj:JMW} and~\ref{conj:bip} and Corollaries~\ref{cor:poly}
and~\ref{cor:sep} follow in the same form from either count, so we have used the simpler one.
The linear bound is best possible up to the
constant factor, for every $d$. Indeed, let $k\ge2$ and consider the class of subgraphs of
disjoint unions of copies
of $K_{k,k}$. Every poset with cover graph in this class has components with at most $2k$
elements, so its dimension is at most $k$ by Hiraguchi's theorem~\cite{Trotter}. On the
other hand, $\nabla_d(K_{k,k})\ge\nabla_0(K_{k,k})=k/2$.
\end{remark}

\begin{remark}[The converse of Corollary~\ref{cor:poly}]\label{rem:converse}
Corollary~\ref{cor:poly} shows that dimension bounds polynomial in the height force
polynomial expansion. The converse is false, even if all $\nabla_d$ are bounded by the same
constant. This is shown by the following posets of Joret, Micek and
Wiechert~\cite[Theorem~4 and its proof]{JMWplanar}. For $m\ge1$, let $P$ consist of elements
$a_w$ and $b_w$ for all $0/1$-words $w$ of length $1,\dots,m$, with the relations generated by
\[
   a_{wi}<a_w,\qquad b_w<b_{wi},\qquad a_{w0}<b_{w1},\qquad a_{w1}<b_{w0},
\]
for all $i\in\{0,1\}$ and all words $w$, including the empty one, for which both elements
exist. The height of $P$ is $2m$, and its cover graph has treewidth at most $3$. The elements
$a_w,b_w$ with $|w|=m$ induce the standard example $S_{2^m}$, so $\dim(P)\ge2^m$. The graphs of
treewidth at most $3$ form a class closed under taking minors, and those with $n$ vertices have
fewer than $3n$ edges. So $\nabla_d<3$ for every $d$ on this class.

These cover graphs also have book thickness at most $3$ and queue number at most $2$. For
three pages, let $S(w)$ be the sequence $a_w$, $S(w0)$, $S(w1)$, $b_w$ if $|w|<m$, and $a_w$,
$b_w$ if $|w|=m$. Order the elements as in $S(0)$, $S(1)$. Apart from edges between consecutive
elements, there are the edges $a_wa_{w1}$, $a_{w0}b_{w1}$ and $b_{w0}b_w$. Their ends are first
or last elements of $S(w)$, $S(w0)$ or $S(w1)$, so edges that belong to different words $w$ do
not cross, and each of the three kinds fits on one page. For two queues, order the elements in
layers, where the $j$-th layer consists of the triples $a_{u0}$, $b_u$, $a_{u1}$ for all words
$u$ of length $j-1$ in lexicographic order, without the elements that do not exist. All edges
join consecutive layers. The edges from $a_{u0}$ to the next layer and the edges $b_ub_{u1}$ form
one queue, and the edges from $a_{u1}$ to the next layer and the edges $b_ub_{u0}$ form the
other. In each queue the left ends and the right ends come in the same order, so no two of its
edges are nested.
\end{remark}


\section*{Declaration of generative AI and AI-assisted technologies in the writing process}

During the preparation of this work the author used Claude (Anthropic), a
generative AI assistant, for the following tasks: reviewing, proposing and checking arguments, drafting and editing parts of the text.
After using this tool, the author reviewed, verified and edited the content as needed
and takes full responsibility for the content of the publication.

\end{document}